\documentclass{amsart}
\usepackage{fontenc}
\usepackage{lmodern}
\usepackage{amsmath,amssymb,mathtools}
\usepackage{microtype,xurl,enumitem,needspace,etoolbox}
\usepackage[colorlinks=true,allcolors=black,citecolor=blue]{hyperref}

\newtheorem{theorem}{Theorem}[section]
\newtheorem{proposition}[theorem]{Proposition}
\newtheorem{lemma}[theorem]{Lemma}

\newtheorem{conjecture}[theorem]{Conjecture}
\newtheorem{inputconjecture}{Conjecture}

\theoremstyle{definition}
\newtheorem{question}{Question}
\theoremstyle{remark}
\newtheorem{remark}[theorem]{Remark}
\numberwithin{equation}{section}
\newcommand{\OO}{\mathcal O}
\newcommand{\F}{\mathbb F}
\newcommand{\Z}{\mathbb Z}
\newcommand{\Q}{\mathbb Q}
\DeclareMathOperator{\GL}{GL}
\DeclareMathOperator{\Gal}{Gal}
\DeclareMathOperator{\End}{End}

\title[Lifting with prescribed ramification]
{Lifting mod $p$ Galois representations over global fields with prescribed ramification}
\author{Yufan Luo}
\address{Shanghai Institute for Mathematics and Interdisciplinary Sciences (SIMIS), Shanghai 200433, China}
\address{Research Institute of Intelligent Complex Systems, Fudan University, Shanghai 200433, China}

\begin{document}
	\begin{abstract}
		Let $k$ be a finite field of characteristic $p$. In this paper, we investigate the characteristic zero lifting problem for continuous representations $\overline{\rho} : G_{K,S} \to \mathrm{GL}_n(k)$ over a global field $K$ and any set $S$ of primes of $K$, where $G_{K,S}$ is the Galois group of the maximal extension of $K$ unramified outside $S$. Motivated by dimension conjectures for Galois deformation rings over number fields and a conjecture of de Jong over function fields, we propose a comprehensive lifting conjecture. We show that this conjecture follows from these conjectures and establish it in several cases, including over global function fields of characteristic different from $p$ for odd $p$, for $n\leq2$, or for odd $n$ when $k\ne\F_2$ and the residual image contains $\mathrm{SL}_n(k)$, as well as for totally odd two-dimensional representations over totally real number fields, excluding the exceptional case at $p=5$. Moreover, we provide counterexamples showing the necessity of our hypotheses, namely semisimplicity, the choice of $S$, and ramified extensions of the coefficient ring.
	\end{abstract}
	\maketitle
	\setcounter{tocdepth}{1}
	\tableofcontents
	\setcounter{tocdepth}{2}
	
	\section{Introduction}\label{sec:introduction}
	
	\subsection{The lifting problem with prescribed ramification}
	Let $K$ be a global field, and $S$ a (possibly infinite) set of primes of $K$. Write $G_{K,S}$ for the Galois group of the maximal extension of $K$ unramified outside $S$. Let $k$ be a finite field of characteristic $p$ and $W(k)$ be the ring of infinite Witt vectors over $k$. A \emph{characteristic zero lift} of a continuous representation
	$\bar\rho:G_{K,S}\to\GL_n(k)$ is a continuous representation $\rho:G_{K,S}\to\GL_n(\OO_E)$ such that
	\[
	\rho\bmod\mathfrak m_E=\bar\rho\otimes_k k_E,
	\]
	where $E$ is a finite extension of $W(k)[1/p]$, $\OO_E$ is the ring of integers of $E$, $\mathfrak m_E$ its maximal
	ideal, and $k_E$ its residue field. In this paper, we study the following question.
	
	\begin{question}\phantomsection\label{ques:prescribed}
		Does every continuous representation $\bar\rho:G_{K,S}\to\GL_n(k)$
		admit a characteristic zero lift?
	\end{question}
	
	For this question, we may consider the following conditions.
	
	\begin{enumerate}
		\item If $\operatorname{char}K\ne p$, then $\bar\rho$ is semisimple over $k$.
		\item We allow the lift to take values in $\GL_n(\OO_E)$ for a finite, possibly ramified extension $E$ of $W(k)[1/p]$.
		\item If $K$ is a number field, then $S$ contains the set $S_p$ of primes above $p$ and the set $S_\infty$ of archimedean primes.
		If $K$ is a function field of characteristic $p$, then $S$ is nonempty.
	\end{enumerate}
	
	It turns out that each condition is necessary even when the other two hold. We will provide counterexamples without semisimplicity over a number field and a function field in Theorem~\ref{thm:fixed-support}. We will also give counterexamples over both a number field and a function field when the coefficient extension $E/W(k)[1/p]$ is required to be unramified in Theorem~\ref{thm:witt-coefficients}.
	For \textup{(3)}, lifting can fail if $S$ omits a prime above $p$ in a number field
	or if $S$ is empty in equal characteristic, as shown in parts \textup{(1)} and
	\textup{(2)} of Theorem~\ref{thm:ramification-set}, respectively.
	
	\subsection{Previous work and the lifting conjecture}
	First, we consider the case of number fields. Ramakrishna constructed characteristic zero lifts of two-dimensional
	representations over $\Q$ by allowing ramification at auxiliary primes
	\cite{Ram,Ram02}. Fakhruddin, Khare, and Patrikis extended this method in \cite{FKP21,FKP22}. For totally odd two-dimensional representations over totally real fields, Emerton, Gee, Pan, and Zhu construct characteristic zero lifts lying on arbitrary prescribed components of local deformation rings, under some residual hypothesis \cite[Theorem~4.2.1]{EGPZ}. For a fixed finite set $S$, Mazur's deformation theory relates the existence of a characteristic zero lift of an absolutely irreducible $\bar\rho$ to the non-zeroness of the generic fiber of the universal deformation ring of $\bar{\rho}$. For odd $p$, the dimension of the special
	fiber is predicted by Mazur's dimension conjecture \cite[Section~1.10]{Mazur}. For $p=2$, the dimension formula for the special fiber is predicted by the
	author's modified conjecture \cite[Conjecture~8.2]{LuoDim}. We summarize these into the following conjecture.
	
	\begin{inputconjecture}\cite{Mazur}\cite[Conjecture 8.2 and Proposition 8.3]{LuoDim}\label{conj:number-field-dimension}
		Let $K$ be a number field, let $k$ be a finite field of characteristic
		$p$, and let $S$ be a finite set of primes of $K$ containing $S_p\cup S_\infty$. Let $\bar\rho:G_{K,S}\to\GL_n(k)$ be a continuous absolutely irreducible representation, and let $R_{\bar\rho}$ be the universal deformation
		ring of $\bar{\rho}$ over $W(k)$.
		If $p>2$, then we have
		\[
		\dim(R_{\bar\rho}/pR_{\bar\rho})
		=\dim_k H^1(G_{K,S},\operatorname{ad}\bar\rho)
		-\dim_k H^2(G_{K,S},\operatorname{ad}\bar\rho),
		\]
		where $\operatorname{ad}\bar\rho$ is the adjoint representation of $\bar\rho$.
		If $p=2$, then we have
		\[
		\dim(R_{\bar\rho}/2R_{\bar\rho})=D(K,n):=1+n^2r_2(K)+r_1(K)\left\lfloor\frac{n^2}{2}\right\rfloor,
		\]
		where $r_1(K)$ and $r_2(K)$ are the numbers of real and complex primes of $K$, respectively.
		
		In particular, in either case, we always have $R_{\bar\rho}[1/p]\ne0$.
	\end{inputconjecture}
	
	Next, we consider the case of function fields. It is well known that if $K$ is a global function field of characteristic $p$
	and $S$ is a nonempty set of primes of $K$, then every continuous representation
	$\bar\rho:G_{K,S}\to\GL_n(k)$ admits a lift to $\GL_n(W(k))$; see
	\cite[Theorem~1.7]{ff:Bockle} and \cite[Theorem~0.2]{EmertonKisin}. Over function fields of characteristic different from $p$, a related conjecture is the following de Jong's conjecture on the geometric image of an arithmetic representation.
	
	\begin{inputconjecture}\cite[Conjecture~2.3]{ff:deJong}\label{conj:de-jong-curves}
		Let $X$ be a smooth geometrically connected curve over a finite field
		$\F_q$ of characteristic $\ell\ne p$, and let $F$ be a local field of
		characteristic $p$. For every $n\geq1$ and every continuous representation $\rho:\pi_1(X)\to\GL_n(F)$ of the arithmetic fundamental group $\pi_{1}(X)$, the image of the geometric fundamental group $\pi_1(X_{\overline{\F}_q})$ under $\rho$ is finite.
	\end{inputconjecture}
	
	De Jong proved Conjecture~\ref{conj:de-jong-curves} in the case of $n=2$; see \cite[Corollary~4.10]{ff:deJong}. For odd $p$ it holds for any $n\geq 1$ by de Jong's reduction \cite[Theorem~2.17]{ff:deJong} and Gaitsgory's
	theorem \cite[Theorem~3.6]{ff:Gaitsgory}. For odd $p$, Drinfeld deduced from Conjecture~\ref{conj:de-jong-curves} that every absolutely irreducible mod $p$ representation of $\pi_1(X)$ admits a characteristic zero lift when $X$ is affine. When $X$ is projective, the result assumes in addition that $p$ does not divide $n$; see \cite[Lemma~E.10.2 and footnote~34]{ff:Drinfeld}.
	
	Motivated by these results and by
	Conjectures~\ref{conj:number-field-dimension} and~\ref{conj:de-jong-curves}, we conjecture that the three necessary conditions above suffice for an affirmative answer to Question \ref{ques:prescribed}.
	
	\begin{conjecture}\label{conj:prescribed}
		Let $K$ be a global field, let $S$ be any set of primes of $K$ and let $k$ be a finite field of characteristic $p$. If $K$ is a number field, assume that
		$S$ contains all archimedean primes and all primes above $p$. If $\operatorname{char}K=p$, assume that $S$ is nonempty.
		Let $\bar\rho:G_{K,S}\to\GL_n(k)$ be a continuous representation.
		If $\operatorname{char}K\ne p$, assume that $\bar\rho$ is semisimple over $k$.
		Then $\bar{\rho}$ admits a characteristic zero lift unramified outside a finite subset of $S$.
	\end{conjecture}
	
	\begin{remark}
		When $n=1$, Conjecture~\ref{conj:prescribed} holds for every $S$
		by taking the Teichm\"uller lift.
	\end{remark}
	
	\subsection{Main results}\label{sec:main-results}
	
	Our first result is the following.
	\begin{theorem}\label{thm:conjectural-inputs}
		If Conjectures~\ref{conj:number-field-dimension} and~\ref{conj:de-jong-curves}
		hold, then Conjecture~\ref{conj:prescribed} holds.
	\end{theorem}
	
	We also prove the basic case of the conjecture as follows.
	
	\begin{proposition}\label{prop:p-solvable}
		Conjecture~\ref{conj:prescribed} holds if the image of $\bar\rho$ is
		$p$-solvable.
	\end{proposition}
	
	\subsubsection{Function field case}
	In the following theorem, we establish Conjecture~\ref{conj:prescribed} over global function fields in all odd residual characteristics and in several cases in residual characteristic $2$.
	\begin{theorem}\label{thm:function-field}
		Let $k$ be a finite field of characteristic $p$, let $K$ be a global
		function field of characteristic different from $p$, and let $S$ be any
		set of primes of $K$. Then a continuous semisimple representation
		$\bar\rho:G_{K,S}\to\GL_n(k)$ admits a characteristic zero lift unramified outside a finite subset of $S$ if
		at least one of the following holds.
		\begin{enumerate}
			\item $p\geq 3$.
			\item $n\leq2$.
			\item $n$ is odd, $k\ne\F_2$, and $\bar\rho(G_{K,S})\supseteq\mathrm{SL}_n(k)$.
		\end{enumerate}
	\end{theorem}
	
	In cases \textup{(1)} and \textup{(2)}, Clifford theory reduces the
	problem to the geometrically absolutely irreducible case, where we
	use the known cases of de Jong's conjecture to find Frobenius-fixed
	points on the generic fibre of the geometric deformation space.
	In the remaining case of \textup{(3)}, we apply the theorem of
	B\"ockle and Khare \cite[Theorem~1.6]{ff:BockleKhareII} on the cover
	cut out by $\det\bar\rho$ and use the fact that finiteness of the
	geometric image descends along finite covers.
	
	\subsubsection{Number field case}
	
	We say that a two-dimensional representation over a totally real field $K$ is \emph{totally odd} if its determinant takes the value $-1$ on complex conjugation $c_v$ at each real prime $v$. Note that this condition is automatic in characteristic $2$.
	When $p=5$, we say that $\bar\rho$ is \emph{exceptional} if the projective image $\mathrm{Proj}(\bar{\rho})$ of $\bar{\rho}$ is isomorphic to $\mathrm{PGL}_2(\F_5)$ and the field cut out by $\mathrm{Proj}(\bar{\rho})$ contains $\zeta_5$; see \cite[Definition~4.1.1]{EGPZ}.
	
	\begin{theorem}\label{thm:odd-fixed-support}
		Let $K$ be a totally real number field, let $S$ be any set of primes of $K$
		containing $S_p\cup S_\infty$, and let $k$ be a finite field of characteristic $p$.
		Let $\bar\rho:G_{K,S}\to\GL_2(k)$ be a continuous semisimple totally odd
		representation. If $p=5$, assume that $\bar\rho$ is not exceptional.
		Then $\bar\rho$ admits a characteristic zero lift unramified outside a finite subset of $S$.
	\end{theorem}
	
	When the residual image is solvable, the result follows from the
	Fong--Swan theorem. Otherwise, we fix a totally odd lift of
	$\det\bar\rho$ and apply the global lifting theorem of Emerton, Gee,
	Pan, and Zhu \cite[Theorem~4.2.1]{EGPZ} after verifying that the
	corresponding local deformation rings have nonempty generic fibres.

	\subsubsection{Necessity of the hypotheses in Conjecture~\ref{conj:prescribed}}
	It turns out that semisimplicity is necessary in dimension two both over $\Q$ and over function fields of characteristic different from $p$. 
	
	\begin{theorem}\label{thm:fixed-support}
		\begin{enumerate}
			\item Let $S=\{\infty,5,47,83\}$. Then there is a non-semisimple representation $ \bar\rho:G_{\Q,S}\longrightarrow\GL_2(\F_5)$ which has no characteristic zero lift.
			\item Let $C$ be the elliptic curve $y^2=x^3-x$ over $\F_5$, and let $K=\F_5(C)$ be the function field of $C$. Then there is a non-semisimple representation $ \bar\rho:G_{K,\varnothing}
			\longrightarrow\GL_2(\F_4)$ which has no characteristic zero lift.
		\end{enumerate}
	\end{theorem}
	
	Conjecture~\ref{conj:prescribed} allows the coefficient field to be
	ramified over $W(k)[1/p]$. Requiring the coefficient extension to be
	unramified can obstruct lifting on $G_{K,S}$, even in dimension two.
	For a field $F$ of characteristic $p$, we write $W_2(F)$ for its ring
	of $p$-typical Witt vectors of length two.
	
	\begin{theorem}\label{thm:witt-coefficients}
		Let $k=\F_5$. In each of the following cases there exists a continuous
		semisimple representation $\bar\rho:G_{K,S}\to\GL_2(k)$ such that,
		for every finite field extension $k'/k$, the representation
		$\bar\rho\otimes_k k'$ admits no lift over $W_{2}(k')$.
		\begin{enumerate}
			\item $K=\Q$ and $S=\{\infty,5,13613\}$.
			\item $K=\F_q(x)$ and $S=\{P\}$ for some finite field $\F_q$
			of characteristic $7$ and some degree-$5$ prime $P$ of $K$.
		\end{enumerate}
		In particular, neither representation admits a lift to $\GL_2(\OO_E)$
		for any finite unramified extension $E/\Q_5$.
	\end{theorem}
	
	\begin{remark}
		Khare and Larsen show that every continuous two-dimensional representation of the absolute Galois group $G_K$ of a global field $K$ over a field $k'$ of characteristic $p$ lifts to $W_2(k')$, and
		every reducible one lifts to $W(k')$; see \cite[Propositions~3.3 and~3.7]{KhareLarsen}.
		In either example of Theorem~\ref{thm:witt-coefficients}, for any finite field extension $k'/k$, every lift of $\bar\rho\otimes_k k'$
		on $G_K$ over $W_2(k')$ must ramify at a prime outside $S$. This answers affirmatively the question raised in
		\cite[Remark~3.4]{KhareLarsen} of whether lifting modulo $p^2$ can
		force additional ramification.
	\end{remark}
	
	The following theorem gives counterexamples to weakening the hypotheses on $S$ in
	Conjecture~\ref{conj:prescribed}.
	
	\begin{theorem}\label{thm:ramification-set}
		\begin{enumerate}
			\item Let $K=\Q(\sqrt{653})$. Then there is an absolutely irreducible
			representation $\bar\rho:G_{K,S_\infty}\to\GL_2(\F_4)$ which has no
			characteristic zero lift.
			\item For every prime $p$, there are a global function field $K$ and
			a finite field $k$, both of characteristic $p$, and a continuous
			absolutely irreducible representation
			$\bar\rho:G_{K,\varnothing}\to\GL_2(k)$ which has no
			characteristic zero lift.
		\end{enumerate}
	\end{theorem}
	
	\subsection{Organization and notation}
	
	Sections~\ref{ff:section} and~\ref{sec:totally-real-lifts} treat lifting
	over function fields and number fields, respectively.
	Section~\ref{sec:fixed-support-obstruction} constructs non-semisimple
	representations with no characteristic zero lift on $G_{K,S}$.
	Section~\ref{sec:witt-coefficients} gives semisimple examples with no
	lift to Witt vectors of length two on the same group, even after
	extending the residue field. Section~\ref{sec:solvable-and-ramification}
	proves Proposition~\ref{prop:p-solvable} on $p$-solvable images and
	Theorem~\ref{thm:ramification-set} on the hypotheses on $S$.
	
	Throughout this paper, $p$ is a prime number. We denote by $\Q$ the rational number field. If $p$ is a prime number, then we denote by $\Q_p$ the field of $p$-adic numbers and $\zeta_p$ a primitive $p$-th root of unity. For a prime power $q$, let $\F_q$ denote the field with $q$ elements. If $K$ is a field, then we denote by $G_{K}$ the absolute Galois group of $K$, and by $\operatorname{char}K$ the characteristic of $K$. If $X$ is a smooth curve over a finite field, then we denote by $\pi_1(X)$ the \'etale fundamental group of $X$, where we omit base points from the notation throughout. 
	
	If $k$ is a finite field of characteristic $p$, then we denote by $W_m(k)$ the ring of $p$-typical Witt vectors of length $m$, and let $W(k)$ denote the ring of infinite Witt vectors over $k$. For a character $\chi$ with values in $k^\times$,
	$[\chi]$ denotes its Teichm\"uller lift to $W(k)^\times$, and $k(\chi)$
	denotes the one-dimensional $k$-representation on which $g$ acts by
	$\chi(g)$. 	We write $E_{ij}$ for the matrix unit with a $1$ in the $i$-th row and $j$-th column.
	
	\section{Lifting over function fields}
	\label{ff:section}
	
	Let $K$ be a global function field, let $k$ be a finite field of
	characteristic $p$, and let $S$ be a set of primes of $K$.
	When $\operatorname{char}K=p$, Conjecture~\ref{conj:prescribed} is known. Indeed,
	when $S\ne\varnothing$, choose a finite nonempty $T\subseteq S$
	containing all primes at which $\bar\rho$ ramifies. The representation
	of $G_{K,T}$ lifts to $\GL_n(W(k))$ by \cite[Theorem~1.7]{ff:Bockle},
	and this lift pulls back to $G_{K,S}$.
	
	For the rest of this section assume that $\operatorname{char}K\ne p$.
	We may take $S$ finite, since a residual
	representation has finite image and hence factors through $G_{K,T}$
	for some finite $T\subseteq S$. Let $\F_q$ be the full constant
	field of $K$. Write $K_S$ for the maximal separable extension of $K$
	unramified outside $S$ in a fixed separable closure, and put
	$K_\infty=K\overline{\F}_q$. Then we have an exact sequence
	\begin{equation}\label{ff:arithmetic-sequence}
		1\longrightarrow G_{K,S}^{\mathrm{geom}}\longrightarrow G_{K,S}
		\longrightarrow \Gal(\overline{\F}_q/\F_q)\longrightarrow1,
		\qquad G_{K,S}^{\mathrm{geom}}:=\Gal(K_S/K_\infty).
	\end{equation}
	For $d\ge1$, put $K_d=K\F_{q^d}$ and let $S_d$ be the primes of
	$K_d$ above $S$. Then $G_{K_d,S_d}:=\Gal(K_S/K_d)$ is a subgroup of $G_{K,S}$ of index $d$, and
	$G_{K_d,S_d}^{\mathrm{geom}}=G_{K,S}^{\mathrm{geom}}$.
	
	\subsection{Some useful lemmas}
	
	\begin{lemma}\label{ff:scalar-extension}
		Every continuous semisimple representation $G_{K,S}\to\GL_n(k)$
		becomes a direct sum of absolutely irreducible representations over a
		finite extension of $k$.
	\end{lemma}
	
	\begin{proof}
		Let $\Gamma$ be the image of the representation. By semisimplicity, the
		action factors through the semisimple quotient $A$ of $k[\Gamma]$.
		By Artin--Wedderburn and Wedderburn's theorem on finite division rings,
		$A$ is a product of matrix algebras over finite extensions of $k$.
		Choose a finite extension $k'/k$ containing these fields. Then
		$A\otimes_k k'$ is a product of full matrix algebras over $k'$, and hence every module over it is a direct sum of absolutely irreducible modules.
	\end{proof}
	
	\begin{lemma}\label{ff:constant-extension}
		Let $\bar\rho:G_{K,S}\to\GL_n(\overline{\F}_p)$ be a continuous irreducible representation. Then there exist a divisor $d$ of $n$ and a continuous representation
		$\bar\tau:G_{K_d,S_d}\to\GL_{n/d}(\overline{\F}_p)$ whose restriction
		to $G_{K,S}^{\mathrm{geom}}$ is irreducible, such that
		\[
		\bar\rho\simeq\operatorname{Ind}_{G_{K_d,S_d}}^{G_{K,S}}\bar\tau .
		\]
	\end{lemma}
	
	\begin{proof}
		Put $\Gamma=\bar\rho(G_{K,S})$ and $N=\bar\rho(G_{K,S}^{\mathrm{geom}})$, so that $\Gamma/N$ is
		cyclic. Let $V$ be the underlying module and choose a simple
		$N$-submodule $V_0$. Its $\Gamma$-translates span $V$, so $V|_N$
		is semisimple and its isotypic components form one $\Gamma$-orbit.
		Let $W$ be the $V_0$-isotypic component and $I$ its stabilizer.
		Then $V=\operatorname{Ind}_I^\Gamma W$. The module $W$ is irreducible
		under $I$, since the translates of a proper $I$-submodule would give
		a proper $\Gamma$-submodule of $V$.
		
		Write $W|_N=V_0\otimes\overline{\F}_p^{\,e}$ and choose $t\in I$
		generating $I/N$. An intertwiner $A$ on $V_0$ implements conjugation
		by $t$. Schur's lemma expresses the action of $t$ on $W$ as
		$A\otimes B$. An eigenline of $B$ gives an $I$-submodule, so
		irreducibility forces $e=1$. Thus $W|_N$ is irreducible.
		By \eqref{ff:arithmetic-sequence}, the inverse image of $I$ in $G_{K,S}$
		is $G_{K_d,S_d}$, where $d=[\Gamma:I]$. Inflation gives $\bar\tau$ and
		$n=d\dim\bar\tau$. The finitely many matrices and basis changes
		involved are defined over a finite extension of $\F_p$.
	\end{proof}
	
	\subsection{Lifting under de Jong's conjecture}
	
	\begin{proposition}\label{ff:geometric-lift}
		Let $\bar\rho:G_{K,S}\to\GL_n(k)$ be a continuous representation such that its restriction on $G_{K,S}^{\mathrm{geom}}$ is absolutely irreducible. Suppose that for every local field $F$ of characteristic $p$ and every continuous representation
		$r:G_{K,S}\to\GL_n(F)$, the group $r(G_{K,S}^{\mathrm{geom}})$ is
		finite. Then $\bar\rho$ admits a characteristic zero lift. Moreover, the conclusion holds unconditionally if $p$ is odd or $n\le2$.
	\end{proposition}
	
	\begin{proof}
		Let $C$ be the smooth projective curve over $\F_q$ with function field $K$,
		and put $U=C\setminus S$. We identify
		$G_{K,S}$ with $\pi_1(U)$ and
		$G_{K,S}^{\mathrm{geom}}$ with
		$\pi_1(U_{\overline{\F}_q})$.
		Let $R$ be the universal deformation ring over $W(k)$ of
		$\bar\rho|_{G_{K,S}^{\mathrm{geom}}}$ and choose a representative
		$r_R:G_{K,S}^{\mathrm{geom}}\to\GL_n(R)$ of the universal deformation. By \cite[Lemma~8.1]{EsnaultKerz}, we have $R\simeq W(k)[[t_1,\ldots,t_b]]$ for some nonnegative integer $b$. Choose $\phi\in G_{K,S}$ lifting arithmetic Frobenius and any matrix
		$M\in\GL_n(W(k))$ reducing to $\bar\rho(\phi)$. The representation
		\[
		\sigma(h)=M^{-1}r_R(\phi h\phi^{-1})M
		\qquad(h\in G_{K,S}^{\mathrm{geom}})
		\]
		is again a deformation of $\bar\rho|_{G_{K,S}^{\mathrm{geom}}}$.
		This construction gives an automorphism of the geometric deformation
		functor, hence a continuous $W(k)$-algebra automorphism $\Phi$ of $R$.
		By universality and the definition of strict equivalence, there is
		a matrix $P\in 1+M_n(\mathfrak m_R)$ such that
		\[
		\Phi(r_R(h))
		=P M^{-1}r_R(\phi h\phi^{-1})M P^{-1}
		\qquad(h\in G_{K,S}^{\mathrm{geom}}),
		\]
		where $\Phi$ is applied to each matrix entry. Put
		\[
		B=R/(\Phi(t_1)-t_1,\ldots,\Phi(t_b)-t_b),
		\]
		and let $\pi:R\twoheadrightarrow B$ be the quotient map.
		Set $r_B=\pi_*r_R$. Since $\pi\circ\Phi=\pi$, the preceding
		identity gives
		\[
		r_B(h)
		=\pi(PM^{-1})\,r_B(\phi h\phi^{-1})\,\pi(MP^{-1}).
		\]
		Thus the matrix
		\[
		T:=\pi(MP^{-1})\in\GL_n(B)
		\]
		satisfies $T\bmod\mathfrak m_B=\bar\rho(\phi)$ and
		\[
		r_B(\phi h\phi^{-1})=T r_B(h)T^{-1}
		\qquad(h\in G_{K,S}^{\mathrm{geom}}).
		\]
		
		Since the group $\GL_n(B)$ is profinite, the powers $T^z$ are defined
		continuously for $z\in\widehat{\Z}$. Similarly,
		$z\mapsto\phi^z$ is a continuous section of
		$G_{K,S}\to\widehat{\Z}$, and every element of $G_{K,S}$ has a
		unique expression $h\phi^z$ with
		$h\in G_{K,S}^{\mathrm{geom}}$ and $z\in\widehat{\Z}$.
		By continuity, the displayed conjugation identity also holds
		with $\phi$ and $T$ replaced by $\phi^z$ and $T^z$.
		Consequently, the formula
		\[
		\rho_B(h\phi^z)=r_B(h)T^z
		\qquad
		(h\in G_{K,S}^{\mathrm{geom}},\ z\in\widehat{\Z})
		\]
		defines a continuous representation
		$\rho_B:G_{K,S}\to\GL_n(B)$ reducing to $\bar\rho$.

		The argument in the proof of
		\cite[Proposition~8.4]{EsnaultKerz} and \cite[Section 3.14]{ff:deJong} shows that $B$ is finite flat
		over $W(k)$ under our assumption.  Then a closed point of its generic fibre gives a characteristic zero lift of $\bar{\rho}$.
		
		For odd $p$, the finiteness hypothesis follows from
		\cite[Theorem~2.17]{ff:deJong} and
		\cite[Theorem~3.6]{ff:Gaitsgory}. For $n\le2$, it holds for every
		$p$ by \cite[Proposition~2.4 and Corollary~4.10]{ff:deJong}.
	\end{proof}
	
	\begin{remark}\label{rem:geometric-lift-determinant}
		De Jong's fixed-determinant lifting theorem assumes $p\nmid n$;
		see \cite[Theorem~3.5]{ff:deJong}.
		For projective curves, this hypothesis is used to establish
		formal smoothness in \cite[Lemma~3.11]{ff:deJong}.
		It is also used in \cite[Lemma~3.13]{ff:deJong} to multiply
		the matrix representing Frobenius by a scalar so that its
		determinant has the prescribed value. This requires extracting
		an $n$-th root.
		
		The proof above follows the arguments of
		\cite[Lemma~8.1 and Proposition~8.4]{EsnaultKerz}, using the
		universal deformation ring of
		$\bar\rho|_{G_{K,S}^{\mathrm{geom}}}$ without fixing the determinant.
		The formal smoothness of this ring does not require $p\nmid n$.
		Moreover, the matrix $T$ is constructed directly from the strict
		equivalence of the geometric deformations, without prescribing
		$\det(T)$ or extracting an $n$-th root. Thus the construction of
		$\rho_B$ also applies when $p\mid n$.
		
		Here $B$ parametrizes geometric deformation classes fixed by
		Frobenius, and $\rho_B$ is a chosen extension of the resulting
		geometric representation to $G_{K,S}$. We do not identify $B$
		with the universal deformation ring of $\bar\rho$.
	\end{remark}
	
	\subsection{Proof of the function field lifting theorem}
	
	\begin{proof}[Proof of Theorem~\ref{thm:function-field} and the function field case of Theorem~\ref{thm:conjectural-inputs}]
		
		We choose a finite subset $T\subseteq S$
		containing the primes at which $\bar\rho$ ramifies, and regard
		$\bar\rho$ as a representation of $G_{K,T}$. Any lift on $G_{K,T}$
		pulls back to $G_{K,S}$.
		
		We first treat case \textup{(3)} of Theorem~\ref{thm:function-field}
		when $p=2$ and $n\ge3$. Write $G_{K,T}=\pi_1(U)$ as in
		Proposition~\ref{ff:geometric-lift}. Let $U'\to U$ be the connected
		finite \'etale cover cut out by $\det\bar\rho$, and view $U'$ over
		its full field of constants. Then $\bar\rho(\pi_1(U'))=\mathrm{SL}_n(k)$.
		Since this group is perfect and the quotient of $\pi_1(U')$ by its
		geometric fundamental group is procyclic, the geometric residual image
		on $U'$ is also $\mathrm{SL}_n(k)$. In particular, $\bar\rho$ is
		geometrically absolutely irreducible on $U$.
		
		Since $n$ is odd and $|k|\ge4$, \cite[Theorem~1.6]{ff:BockleKhareII}
		implies that every deformation of $\bar\rho$ over $k[[t]]$ has finite
		geometric image on $U'$. The same holds on $U$, since the geometric
		fundamental group of $U'$ has finite index in that of $U$.
		By \cite[Theorem~1.3 and Remark~1.5]{ff:BockleKhareII},
		the deformation ring on $U$ with determinant $[\det\bar\rho]$ is
		therefore finite flat over $W(k)$. A closed point of its generic
		fibre gives the desired lift on $G_{K,T}$.
		
		For the remaining cases, semisimplicity and
		Lemmas~\ref{ff:scalar-extension} and~\ref{ff:constant-extension}
		give a finite extension $k'/k$ over which
		\[
		\bar\rho\otimes_k k'\simeq
		\bigoplus_i\operatorname{Ind}_{G_{K_{d_i},T_{d_i}}}^{G_{K,T}}\bar\tau_i ,
		\]
		with multiplicities. Here $T_d$ is the set of primes of $K_d$ above
		$T$, each $\bar\tau_i$ is absolutely irreducible on
		$G_{K,T}^{\mathrm{geom}}$, and its rank $n_i$ satisfies $d_i n_i\le n$.
		
		If $p$ is odd or $n\le2$, Proposition~\ref{ff:geometric-lift} gives
		a lift $\tau_i$ of each $\bar\tau_i$ on $G_{K_{d_i},T_{d_i}}$,
		since $n_i\le n$.
		For Theorem~\ref{thm:conjectural-inputs}, the assumed
		Conjecture~\ref{conj:de-jong-curves} gives the finiteness
		hypothesis of Proposition~\ref{ff:geometric-lift} for each
		$G_{K_{d_i},T_{d_i}}$ in rank $n_i$. This gives lifts $\tau_i$
		of all the constituents in the displayed decomposition.
		
		Choose a common finite coefficient extension $E/W(k')[1/p]$. Each
		$G_{K_{d_i},T_{d_i}}$ has finite index in $G_{K,T}$, so induction
		on the integral lattices is continuous and commutes with reduction.
		The direct sum of the induced representations therefore reduces to
		$\bar\rho\otimes_k k_E$ up to isomorphism. Lifting the residual
		change of basis gives the required lift on $G_{K,T}$.
	\end{proof}
	
	\begin{remark}\label{ff:bounded-conductor}
		Theorem~\ref{thm:function-field} also verifies new cases of the
		bounded-conductor finiteness conjecture for global function fields
		of characteristic different from $p$; see \cite[Conjecture~1.2]{LuoFiniteness} and \cite[Conjecture~1.2]{LX26}. Indeed, using the same argument in \cite[Theorem~1.3]{LuoFiniteness}, we can prove the
		bounded-conductor finiteness conjecture for each odd $n\ge3$ when $k\ne\F_2$ and the residual image contains $\mathrm{SL}_n(k)$. More generally, if Conjecture \ref{conj:prescribed} holds, then so does the bounded-conductor finiteness conjecture for global function fields of characteristic different from $p$.
	\end{remark}
	
	\section{Lifting over number fields}\label{sec:totally-real-lifts}
	
	\subsection{Lifting under the dimension conjecture}\label{sec:lifting-dimension-conjecture}
	
	\begin{proof}[Proof of the number field case of Theorem~\ref{thm:conjectural-inputs}]
		We choose a finite set $T\subseteq S$ containing $S_p\cup S_\infty$ and all primes at which $\bar\rho$ ramifies, and we regard $\bar\rho$ as a representation of $G_{K,T}$. If $\bar\rho$ is absolutely irreducible, then let $R_{\bar\rho}$ denote the universal deformation ring $R_{\bar\rho}$ of $\bar{\rho}$. By Conjecture~\ref{conj:number-field-dimension}, we have $R_{\bar\rho}[1/p]\ne0$. Then a closed point of
		$\operatorname{Spec} R_{\bar\rho}[1/p]$ gives a characteristic zero lift of $\bar{\rho}$. In general, our claim follows from Lemma~\ref{ff:scalar-extension}.
	\end{proof}
	
	\begin{remark}\label{rem:bockle-even}
		Assume $p>2$. B\"ockle's conjecture
		\cite[Conjecture~1.4]{BockleFiniteness} provides another
		sufficient condition in the even case. More precisely, if this
		conjecture holds for all totally real number fields, then
		Conjecture~\ref{conj:prescribed} holds for a totally real number
		field $K$ whenever every absolutely irreducible constituent of
		$\bar\rho\otimes_k\overline{k}$ is even, meaning that each complex
		conjugation acts as a scalar $\pm I$.
		Indeed, the case where the restriction to the cyclotomic
		$\Z_p$-extension is absolutely irreducible follows from
		\cite[Theorem~1.8 and Corollary~1.9]{BockleFiniteness}, and then the general case follows by the argument in the proof of Lemma~\ref{ff:constant-extension}.
	\end{remark}

	\subsection{Two-dimensional representations over totally real fields}
	
	\begin{lemma}\label{lem:local-fixed-determinant}
		Let $\ell\ne p$ be primes and let $F/\Q_\ell$ be a finite extension.
		Let $E/\Q_p$ be a finite extension with ring of integers $\OO$
		and residue field $k$, and let
		$\bar\rho:G_F\to\GL_2(k)$ be a continuous representation.
		Let $\psi:G_F\to\OO^\times$ be a continuous character satisfying
		$\bar\psi=\det\bar\rho$.
		Then there exist a finite extension $E'/E$, with ring of
		integers $\OO'$ and residue field $k'$, and a continuous
		representation
		\[
		\rho:G_F\longrightarrow\GL_2(\OO')
		\]
		such that
		\[
		\rho\bmod\mathfrak m_{\OO'}
		\simeq\bar\rho\otimes_k k',
		\qquad
		\det\rho=\psi.
		\]
	\end{lemma}
	
	\begin{proof}
		We allow finite extensions of the coefficient field throughout,
		retaining the notation $\OO$ and $k$.
		If $p\ne2$, choose a lift $\rho^0$ by
		\cite[Theorem~1.1]{LuoLocal}. Since squaring is an automorphism
		of $1+\mathfrak m_{\OO}$, the character
		$\psi(\det\rho^0)^{-1}$ has a square root $\chi$ reducing to $1$.
		Then $\rho^0\otimes\chi$ is the required lift.
		
		Suppose $p=2$, and enlarge $k$ so that $\bar\rho$ is either
		absolutely irreducible or an extension of characters.
		If $\bar\rho=\bar\chi_1\oplus\bar\chi_2$, take
		$[\bar\chi_1]\oplus\psi[\bar\chi_1]^{-1}$, where brackets
		denote Teichm\"uller lifts.
		Every nonsplit extension of characters is a self-extension:
		local Tate duality and the local Euler characteristic formula
		give $H^1(G_F,k(\theta))=0$ for every nontrivial character $\theta$.
		Thus, after replacing $(\bar\rho,\psi)$ by
		$(\bar\rho\otimes\bar\chi^{-1},\psi[\bar\chi]^{-2})$,
		we may assume in this case that $\bar\rho$ is an extension of $1$
		by $1$ and $\bar\psi=1$.
		
		Let $q$ be the residue cardinality of $F$, and let
		$I_F$ and $P_F$ denote inertia and wild inertia.
		Both $\bar\rho$ and $\psi$ are trivial on $P_F$.
		Choose a topological generator $\tau$ of $I_F/P_F$ and an arithmetic
		Frobenius lift $\phi\in G_F/P_F$ satisfying $\phi\tau\phi^{-1}=\tau^q$.
		Write
		\[
		\bar\rho(\tau)=\begin{pmatrix}1&x\\0&1\end{pmatrix},
		\qquad
		\bar\rho(\phi)=\begin{pmatrix}1&y\\0&1\end{pmatrix},
		\qquad
		\zeta=\psi(\tau),\quad D=\psi(\phi).
		\]
		Then $\zeta^{q-1}=1$.
		Choose lifts $X,Y$ of $x,y$ with $X\ne0$ and
		$(\zeta-1)/X\in\mathfrak m_{\OO}$, after a finite coefficient
		extension if necessary. Set
		\[
		s=\sum_{j=0}^{q-1}\zeta^j,
		\qquad
		u=s+\frac{(\zeta-1)Y}{X}\in1+\mathfrak m_{\OO},
		\qquad
		b^2=D/u,
		\]
		adjoining $b$ if necessary; its reduction is $1$.
		The matrices
		\[
		T=\begin{pmatrix}\zeta&X\\0&1\end{pmatrix},
		\qquad
		\Phi=b\begin{pmatrix}u&Y\\0&1\end{pmatrix}
		\]
		satisfy $\Phi T\Phi^{-1}=T^q$, since
		$(u-s)X=(\zeta-1)Y$. The closure of $\langle T\rangle$
		is pro-$2$, so these matrices define a continuous representation
		of the tame quotient. Its reduction is $\bar\rho$ and its
		determinant is $\psi$. Twisting back gives the desired lift
		in the nonsplit reducible case.
		
		Finally, suppose $\bar\rho$ is absolutely irreducible.
		After enlarging $k$ further, wild inertia acts as a sum of two
		characters, since $\ell$ is odd. If its action is scalar, the
		inertia image is cyclic modulo scalars, and irreducibility forces
		inertia to have two distinct eigenspaces. In either case
		$G_F$ permutes two lines transitively, so
		$\bar\rho\simeq\operatorname{Ind}_{G_L}^{G_F}\bar\theta$
		for a quadratic extension $L/F$.
		Put $\rho^0=\operatorname{Ind}_{G_L}^{G_F}[\bar\theta]$ and
		$\eta=\psi(\det\rho^0)^{-1}$.
		For a local field $M$, write $U_M^1$ for its principal unit group.
		Via local reciprocity, $\eta$ is a principal-unit-valued
		character of $F^\times$, trivial on $U_F^1$.
		Since $F^\times\cap U_L^1=U_F^1$, it extends trivially across
		$U_L^1$ to the open finite-index subgroup $F^\times U_L^1$
		of $L^\times$. Adjoining finitely many roots reducing to $1$
		extends it to a continuous character
		$\xi:L^\times\to1+\mathfrak m_{\OO'}$.
		Regard $\xi$ as a character of $G_L$ and set
		$\rho=\operatorname{Ind}_{G_L}^{G_F}([\bar\theta]\xi)$.
		Then $\rho$ lifts $\bar\rho$, and the determinant formula
		for induction and the compatibility of local reciprocity
		with transfer give
		\[
		\frac{\det\rho}{\det\rho^0}
		=\xi\circ\operatorname{Ver}_{G_F}^{G_L}=\eta.
		\]
		Thus $\det\rho=\psi$.
	\end{proof}
	
	We write $\epsilon_p$ for the $p$-adic cyclotomic character and
	$\bar\epsilon_p$ for its reduction. 
	
	\begin{proof}[Proof of Theorem~\ref{thm:odd-fixed-support}]
		Let $T$ be the set of primes of $K$ consisting of $S_p\cup S_\infty$ and the primes at which $\bar\rho$ is ramified. Then $T$ is a finite subset of $S$, and it suffices to lift $\bar\rho$ on $G_{K,T}$. If $\bar{\rho}(G_{K,T})$ is solvable, then we are done by Proposition~\ref{prop:p-solvable}. Thus we may assume that $\bar{\rho}(G_{K,T})$ is nonsolvable. In particular, the restriction of $\bar{\rho}$ on $G_{K(\zeta_p)}$ is absolutely irreducible.
		
		Put $\Sigma=T\setminus S_\infty$ and $	\psi_1=\epsilon_p^{-1}[\bar\epsilon_p\det\bar\rho] $ as in \cite[Definition~3.1.1]{EGPZ}. Then $\psi_1$ lifts
		$\det\bar\rho$, is unramified outside $T$ and de Rham above $p$,
		and satisfies $\psi_1(c)=-1$ for every complex conjugation $c\in G_{K}$.
		For $v\mid p$, put
		$E_v=K_v(\varpi_v^{1/(q_v-1)})$, where $\varpi_v$ is a
		uniformizer of $K_v$ and $q_v$ is its residue field cardinality.
		Over a sufficiently large coefficient DVR $\OO$, we use the notation
		of \cite[Definition~2.1.2]{EGPZ} and set
		\[
		\overline R_v^{\psi_1}=
		\begin{cases}
			R_v^{[0,1]_v,E_v,\psi_1}, & v\mid p,\\
			R_v^{\psi_1}, & v\nmid p.
		\end{cases}
		\]
		For $v\mid p$, the generic fibre of $\overline R_v^{\psi_1}$ is nonempty by
		\cite[Proposition~3.1.2]{EGPZ}.
		For each $v\in\Sigma$ with $v\nmid p$, applying
		Lemma~\ref{lem:local-fixed-determinant} to
		$\bar\rho|_{G_{K_v}}$ and $\psi_1|_{G_{K_v}}$, we obtain
		$R_v^{\psi_1}[1/p]\ne0$.
		Thus
		\[
		\mathcal S=
		\bigl(\psi_1,\Sigma,
		\{\overline R_v^{\psi_1}\}_{v\in\Sigma}\bigr)
		\]
		is a global deformation problem in the sense of
		\cite[Definition~2.1.2]{EGPZ}.
		Since $\bar\rho$ and $\psi_1$ are totally odd,
		$\bar\rho|_{G_{K(\zeta_p)}}$ is absolutely irreducible,
		the residual image is nonsolvable, and $\bar\rho$ is
		nonexceptional when $p=5$, \cite[Theorem~4.2.1]{EGPZ} yields
		\[
		R_{\mathcal S}[1/p]\ne0.
		\]
		
		Finally, a closed point of $\operatorname{Spec} R_{\mathcal S}[1/p]$ gives a characteristic zero lift of $\bar{\rho}$. This completes the proof of our theorem.
	\end{proof}
	
	\begin{remark}
		The proof of Theorem~\ref{thm:odd-fixed-support} would also apply to
		exceptional representations at $p=5$ if \cite[Theorem~4.2.1]{EGPZ}
		were extended to that case. As suggested in \cite[Remark~1.1.5]{EGPZ},
		the methods of Khare and Thorne \cite{KhareThorne} may yield such an extension.
	\end{remark}
	
	\section{A non-semisimple representation that has no characteristic zero lift}\label{sec:fixed-support-obstruction}
	
	Set $q=83$ and $S=\{\infty,5,47,q\}$. Let $k=\F_5$, let $\omega$ and $\epsilon$ be the mod $5$ and $5$-adic
	cyclotomic characters of $G_\Q$, and put $t=\sqrt{-47}$ and $L=\Q(t)$.
	Let $\eta:G_\Q\to\{\pm1\}\subset\F_5^\times$ be the quadratic
	character corresponding to $L/\Q$, and write $\alpha=\omega\eta$.
	The same character $\eta$ will be used over $k$
	and over $\Z_5$.
	
	\subsection{An obstruction}
	
	For a number field $M$, write $S_M$ for the primes above $S$.
	
	\begin{lemma}\label{fs:lem:kummer}
		Let $M/\Q$ be quadratic and unramified outside $S$, with character
		$\theta$. Write $(-)^-$ for the minus eigenspace of $\Gal(M/\Q)$.
		Then there is an exact sequence
		\begin{equation}\label{fs:eq:obstruction}
			0\longrightarrow
			\bigl(\OO_{M,S_M}^{\times}/(\OO_{M,S_M}^{\times})^5\bigr)^-
			\longrightarrow H^1(G_{\Q,S},k(\omega\theta))
			\xrightarrow{\operatorname{ob}_S}
			\operatorname{Cl}(\OO_{M,S_M})[5]^-\longrightarrow0.
		\end{equation}
		If a class in the middle lifts, after extending the residue field,
		to $H^1(G_{\Q,S},\OO(\epsilon\theta))$, where $\OO$ is the ring of
		integers in a finite extension of $\Q_5$, then its image under
		$\operatorname{ob}_S$ is zero.
	\end{lemma}
	
	\begin{proof}
		Put $U=\OO_{M,S_M}^\times$ and $A=\operatorname{Cl}(\OO_{M,S_M})$.
		Kummer theory gives
		\begin{equation}\label{fs:eq:kummer-level}
			0\longrightarrow U/U^{5^n}\longrightarrow
			H^1(G_{M,S_M},\mu_{5^n})\longrightarrow A[5^n]\longrightarrow0.
		\end{equation}
		The transition on the finite class group is multiplication by $5$,
		so its inverse limit is zero. The finite groups in these sequences
		and the $H^0$ groups satisfy Mittag--Leffler. Hence
		$H^1(G_{M,S_M},\Z_5(1))$ is the pro-$5$ completion of $U$,
		whose reduction has image $U/U^5$.
		Quadratic descent, with $2$ invertible, identifies the cohomology
		twisted by $\theta$ with the minus eigenspace. This gives
		\eqref{fs:eq:obstruction} and its integral reduction image.
		Since $\OO$ is finite free over $\Z_5$, the same description holds
		after scalar extension. Extending the residue field cannot kill
		a nonzero class-group obstruction.
	\end{proof}
	
	\subsection{The extension class}
	
	Put $\gamma=(9+t)/2$, so $N_{L/\Q}(\gamma)=32$. The discriminant of
	$L$ is $-47\equiv1\pmod8$, hence $2$ splits. Since
	$\gamma+\bar\gamma=9$, where $\bar\gamma$ denotes complex conjugation of $\gamma$ in $L$, the ideals $(\gamma)$ and $(\bar\gamma)$ are
	coprime. Thus $(\gamma)=\mathfrak p^5$ for one of the two primes
	$\mathfrak p$ above $2$. If $\mathfrak p$ were principal, an element
	$(x+yt)/2\in\OO_L$ of norm $2$ would give integers $x,y$ satisfying
	$x^2+47y^2=8$. This is impossible, so $[\mathfrak p]$ has exact order
	$5$ in $\operatorname{Cl}(\OO_L)$.
	
	Take $b=6+t$. Since $N_{L/\Q}(b)=q=83$ and $q$ does not divide
	the discriminant of $L$, we have
	$q\OO_L=\mathfrak q\overline{\mathfrak q}$ with
	$\mathfrak q=(b)\ne\overline{\mathfrak q}$. Set
	\[
	A=\frac{\gamma b}{\bar\gamma\,\bar b}\in L^\times.
	\]
	The prime $5$ is inert in $L$ since $-47\equiv3\pmod5$, and the prime
	over $47$ is $(t)$. Thus all finite primes in $S_L$ are principal and
	$[\mathfrak p]$ retains order $5$ in $\operatorname{Cl}(\OO_{L,S_L})$.
	In $\OO_{L,S_L}$ we have
	\[
	(A)=(\mathfrak p/\overline{\mathfrak p})^5 .
	\]
	Consequently the mod $5$ Kummer class of $A$ is unramified outside
	$S_L$. Since $\bar A=A^{-1}$, it lies in the minus eigenspace.
	Fix an identification $\mu_5\simeq k(\omega)$ and twist by $\eta$.
	Quadratic descent as in Lemma~\ref{fs:lem:kummer} gives a class
	$c\in H^1(G_{\Q,S},k(\alpha))$. Its image under
	\eqref{fs:eq:obstruction} is the class of
	$\mathfrak p/\overline{\mathfrak p}$ in the minus eigenspace, with
	the convention that the Kummer boundary of a principal fifth power
	of an ideal is the class of that ideal. As
	$\mathfrak p\overline{\mathfrak p}=(2)$, this image is
	$[\mathfrak p]^2\ne1$. At $\mathfrak q$ and $\overline{\mathfrak q}$
	the valuations of $A$ are $1$ and $-1$, respectively. Adjoining a
	fifth root therefore requires ramification there, even after an
	unramified local extension containing $\mu_5$. Since $q$ splits in
	$L$, the restriction of $c$ to inertia at $q$ is nonzero.
	
	Choose a continuous cocycle $c(g)$ representing this class and define
	\[
	\bar\rho:G_{\Q,S}\longrightarrow\GL_2(k),\qquad
	\bar\rho(g)=\begin{pmatrix}\alpha(g)&c(g)\\0&1\end{pmatrix}.
	\]
	Since $c\ne0$ in $H^1(G_{\Q,S},k(\alpha))$, this extension of $1$
	by $\alpha$ is nonsplit, hence $\bar\rho$ is not semisimple.
	
	\subsection{Proof of Theorem~\ref{thm:fixed-support}\textup{(1)}}
	
	\begin{lemma}\label{fs:lem:opposite}
		One has $H^1(G_{\Q,S},k(\alpha^{-1}))=0$.
	\end{lemma}
	\begin{proof}
		Write $\alpha^{-1}=\omega\eta'$, where $\eta'=\omega^2\eta$. The
		quadratic character $\omega^2$ cuts out $\Q(\sqrt5)$, so $\eta'$
		cuts out $L'=\Q(\sqrt{-235})$. Its discriminant is $-235$. The
		Minkowski bound $(2/\pi)\sqrt{235}<10$ shows that the class group
		is generated by prime ideals of norm at most $9$. The primes
		$2,3,7$ are inert, since $-235$ is $5$ modulo $8$, $2$ modulo $3$,
		and $3$ modulo $7$. Their prime ideals are principal. The only
		remaining possibility is the ramified prime above $5$, whose square
		is principal. Thus the class group has exponent dividing $2$.
		
		The primes $5$ and $47$ are ramified in $L'$. At $q$ the character
		$\eta$ is trivial and $\omega^2$ is nontrivial because $q\equiv3\pmod5$,
		so $q$ is inert in $L'$. Hence each finite prime in $S_{L'}$ is fixed
		by conjugation. For an $S_{L'}$-unit $u$, the quotient $u/\bar u$
		is therefore a global unit of $L'$, hence $\pm1$. Both signs are fifth
		powers, so the minus eigenspace of the $S_{L'}$-units modulo fifth
		powers vanishes. The localized class group also has trivial $5$-part.
		Now \eqref{fs:eq:kummer-level} for $n=1$ and descent with the quadratic
		twist $\eta'$ give the assertion.
	\end{proof}
	
	\begin{proof}[Proof of Theorem~\ref{thm:fixed-support}\textup{(1)}]
		Suppose $\bar\rho$ has a lift $\rho$ to the integers $\OO$ of a finite
		extension of $\Q_5$, with uniformizer $\pi$ and residue field $k_\OO$.
		We first make it upper triangular by a strict basis change.
		If all lower-left entries are divisible by $\pi^j$, matrix
		multiplication shows that
		\[
		g\longmapsto
		\overline{\pi^{-j}\rho(g)_{21}}\,\alpha(g)^{-1}
		\in Z^1(G_{\Q,S},k_\OO(\alpha^{-1})).
		\]
		By Lemma~\ref{fs:lem:opposite} and scalar extension, this is a
		coboundary. A basis change $I+\pi^j xE_{21}$ therefore kills these
		entries modulo $\pi^{j+1}$. Starting at $j=1$, the basis changes
		converge to one reducing to the identity. Write $\chi_1,\chi_2$ for
		the resulting diagonal characters and $\beta=\chi_1/\chi_2$.
		
		By Kronecker--Weber the maximal abelian pro-$5$ quotient of $G_{\Q,S}$
		is the cyclotomic $\Z_5$-quotient. Indeed neither $47-1$ nor $q-1$
		is divisible by $5$, so the only pro-$5$ factor comes from
		$1+5\Z_5$ at $5$. In particular, dividing the diagonal characters by
		their residual Teichm\"uller lifts gives characters unramified at $q$.
		The residual diagonal characters are also unramified there.
		Since the residual inertia at $q$ is nonzero, a generator of tame
		pro-$5$ inertia has image $I+xE_{12}$ with $x\ne0$. If $\sigma$ is
		arithmetic Frobenius at $q$, the tame relation gives
		$\beta(\sigma)x=qx$ and hence $\beta(\sigma)=q$ in $\OO$.
		The character $\epsilon\eta$ also takes the value $q$ on $\sigma$.
		Since $q^4\equiv8^4\equiv21\pmod{25}$, the image of $\sigma$
		topologically generates the cyclotomic $\Z_5$-quotient. The pro-$5$
		character $\beta/(\epsilon\eta)$ is therefore trivial.
		
		The upper right entry of the lift, divided by $\chi_2$, is now a
		cocycle with coefficients in $\OO(\epsilon\eta)$ reducing to $c$ after
		residue extension. By Lemma~\ref{fs:lem:kummer} this would force
		$\operatorname{ob}_S(c)=0$, contradicting the class
		$[\mathfrak p]^2$ computed above. This excludes all characteristic zero
		lifts on $G_{\Q,S}$.
		
	\end{proof}
	
	\subsection{Proof of Theorem~\ref{thm:fixed-support}\textup{(2)}}
	
	\begin{proof}[Proof of Theorem~\ref{thm:fixed-support}\textup{(2)}]
		The three nonzero points of $C[2]$ are $(0,0)$, $(1,0)$, and $(-1,0)$.
		Thus $[2]:C\to C$ is a geometrically connected finite \'etale Galois
		cover with group $C[2](\F_5)$. Choose an additive isomorphism
		$\lambda:C[2](\F_5)\xrightarrow{\sim}\F_4$ and define
		\[
		\bar\rho:\pi_1(C)\twoheadrightarrow C[2](\F_5)
		\longrightarrow\GL_2(\F_4),\qquad
		v\longmapsto\begin{pmatrix}1&\lambda(v)\\0&1\end{pmatrix}.
		\]
		This representation is everywhere unramified. Since its image contains a nonidentity unipotent matrix, the extension of the two trivial characters is nonsplit.
		
		Let $T=T_2C$ and write $\bar t$ for the image of $t\in T$ in
		$T/2T=C[2](\F_5)$. The geometric fundamental group of $C$ is abelian
		and its pro-$2$ factor is $T$ \cite[Section~15, Remark~15.3]{MilneAV}.
		On $T$ the covering $[2]$ induces the quotient $T\to T/2T$, so
		$\bar\rho(t)=I+\lambda(\bar t)E_{12}$.
		The origin gives a section of the arithmetic fundamental group
		sequence. Write $F$ for the image of arithmetic Frobenius under this
		section and $B$ for its action on $T$. All points of $C[2]$ are rational,
		so $B\equiv I\bmod 2$. A direct count gives $\#C(\F_5)=8$.
		By the Frobenius point count
		\cite[Chapter~V, proof of Theorem~2.3.1(a)]{SilvermanAEC},
		\[
		\det(B-I)=8,\qquad
		A:=\frac{B-I}{2}\in\End_{\Z_2}(T),\qquad \det A=2.
		\]
		Consequently the induced map $\bar A$ on $T/2T$ has rank one over $\F_2$.
		
		Suppose that $\rho:\pi_1(C)\to\GL_2(\OO_E)$ is a characteristic zero
		lift. After a finite extension of $E$, the commuting matrices $\rho(T)$
		can be simultaneously triangularized over $E$. Conjugation by $\rho(F)$
		permutes the two diagonal characters of $T$, so both are fixed by $B^2$.
		Since $\det(B^2-I)=\#C(\F_{25})\ne0$, these characters factor through
		the finite group $T/(B^2-I)T$. If they are distinct, $\rho(T)$ is
		simultaneously diagonalizable and its projective image is the image
		of their ratio, a finite cyclic group. Projective reduction would then
		give a cyclic group, whereas the projective image of $\bar\rho(T)$ is
		$(\F_4,+)$.
		
		It remains to consider the case of a single character $\chi$ of
		multiplicity two. We use the original integral basis of the lift.
		Every $\chi(t)$ is a unit reducing to $1$, since $\bar\rho(t)$ is
		unipotent. Choose $t_0\in T$ with $\lambda(\bar t_0)=1$ and set
		$N=\chi(t_0)^{-1}\rho(t_0)-I$. Then $N^2=0$ and $N$ reduces to
		the matrix unit $E_{12}$. Its centralizer in $M_2(E)$ is $EI+EN$.
		Hence there is a unique function $h:T\to E$ such that
		\[
		\rho(t)=\chi(t)(I+h(t)N).
		\]
		The upper right entry of $N$ is a unit, so $h$ is integral and
		$h(t)\bmod\mathfrak m_E=\lambda(\bar t)$. Moreover, $h(t_0)=1$,
		and $N^2=0$ makes $h$ a continuous additive, hence $\Z_2$-linear, map.
		Since $\chi\circ B=\chi$, conjugating this identity by $\rho(F)$ first
		at $t_0$ and then at $t$ gives $h(Bt)=d\,h(t)$ with $d=h(Bt_0)$.
		Using $B=I+2A$ and evaluating at $t_0$, we obtain
		\[
		h(At)=\gamma h(t),\qquad \gamma=\frac{d-1}{2}=h(At_0)\in\OO_E.
		\]
		Reduction gives $\lambda\circ\bar A=\bar\gamma\,\lambda$ as maps to
		$k_E$. The left side has $\F_2$-rank one since $\lambda$ is an
		isomorphism onto $\F_4$. The right side has rank zero or two according
		as $\bar\gamma$ is zero or nonzero. This contradiction excludes every
		characteristic zero lift.
	\end{proof}
	
	\section{Obstructions to Witt vector lifts}\label{sec:witt-coefficients}
	
	In this section, our goal is to prove Theorem~\ref{thm:witt-coefficients}. The following lemma shows
	that in each example it suffices to rule out a lift over $W_2(\F_5)=\Z/25\Z$.
	The final assertion follows by reduction modulo $25$, since
	$\OO_E/25\OO_E\simeq W_2(k_E)$ for every finite unramified extension
	$E/\Q_5$ with residue field $k_E$.
	
	\begin{lemma}\label{wr:lem:witt-descent}
		Let $\bar\rho:G\to\GL_2(\F_5)$ be a continuous representation of a
		profinite group $G$ and let $k'/\F_5$ be any field extension.
		If $\bar\rho\otimes_{\F_5}k'$ lifts over $W_2(k')$, then $\bar\rho$
		lifts over $\Z/25\Z$.
	\end{lemma}
	\begin{proof}
		Put $M=M_2(\F_5)$ with the conjugation action through $\bar\rho$. In the
		reduction map $\GL_2(\Z/25\Z)\to\GL_2(\F_5)$, the kernel identifies with the
		additive group of $M$ by $X\mapsto I+5\widetilde X$, where
		$\widetilde X$ is any lift of $X$. Choose a set-theoretic section of
		the reduction map and compose it with $\bar\rho$ to obtain continuous
		matrix lifts $R_g$. The factors $R_g R_h R_{gh}^{-1}$ define a class
		in $H^2_{\mathrm{cont}}(G,M)$. It vanishes precisely when a continuous
		$M$-valued $1$-cochain corrects the $R_g$ to a homomorphism.
		
		Let $\Omega$ be an algebraic closure of $k'$. A lift over $W_2(k')$
		extends to one over $W_2(\Omega)$. Since $\Omega$ is perfect,
		$W_2(\Omega)=W(\Omega)/25W(\Omega)$, and the reduction kernel over
		$\Omega$ identifies in the same way with $M\otimes_{\F_5}\Omega$.
		The map $\Z/25\Z\to W_2(\Omega)$ carries the factors above to those for
		$\bar\rho\otimes_{\F_5}\Omega$. Choose an $\F_5$-linear map
		$t:\Omega\to\F_5$ with $t(1)=1$.
		Then $1\otimes t$ retracts $M\otimes_{\F_5}\Omega$ onto $M$
		$G$-equivariantly. Both modules are discrete, so this retraction also
		splits the map on continuous cohomology. The obstruction vanishes over
		$\Omega$ by hypothesis and hence already over $\F_5$.
	\end{proof}
	
	\begin{lemma}\label{wr:lem:unipotent-power}
		Let $N=E_{12}$. Then every matrix $V\in\GL_2(\Z/25\Z)$ reducing to
		$I+N$ satisfies $V^5=I+5N$.
	\end{lemma}
	\begin{proof}
		Put $U=I+N$ over $\Z/25\Z$ and write $V=U+5X$. Then we have
		\[
		V^5=U^5+5\sum_{j=0}^{4} U^j X U^{4-j}.
		\]
		Modulo $5$ the summand is $(I+jN)X(I+(-1-j)N)$. Its entries are
		polynomials of degree at most two in $j$, and each of $1,j,j^2$
		sums to zero over $\F_5$. Thus $V^5=U^5=I+5N$.
	\end{proof}
	
	\subsection{The number field example}\label{wr:n:subsec}
	
	Set $q=13613$ and $S=\{\infty,5,q\}$. We construct the representation
	in Theorem~\ref{thm:witt-coefficients}\textup{(1)} and use the Frobenius elements above $7$
	to rule out a lift modulo $25$ by global reciprocity.
	
	\subsubsection{The representation}
	Let $L$ be the splitting field of
	\[
	h(Y)=Y^6-13Y^4-7Y^3+44Y^2+40Y-9.
	\]
	By \cite[Section~5.1, (5.1)]{Kim2016}, this is a totally real $A_5$-extension
	unramified outside $q$, with inertia of order two at $q$.
	The polynomial discriminant is $q^2$.
	The action on the six roots identifies with the action on the Sylow
	$5$-subgroups of $A_5$, since a root stabilizer has order ten and is
	the normalizer of its unique Sylow $5$-subgroup.
	
	Fix an identification $\Gal(L/\Q)=\mathrm{PSL}_2(\F_5)$. The
	obstruction to lifting the corresponding projective representation
	through $\mathrm{SL}_2(\F_5)$ belongs to
	$H^2(G_{\Q},\{\pm1\})=\operatorname{Br}(\Q)[2]$. At each finite prime
	different from $q$ an unramified Frobenius can be lifted, and at
	infinity the projective representation is trivial. Brauer reciprocity
	therefore gives a continuous global lift. To remove extra scalar
	ramification at an odd prime $\ell\notin S$, twist by the character of
	the quadratic field of discriminant $(-1)^{(\ell-1)/2}\ell$. Its
	restriction to inertia is the unique nontrivial quadratic inertia
	character. At $2$, the lift differs from an unramified local lift
	by a quadratic character. Its restriction to $\Z_2^\times$ under
	local reciprocity extends to a quadratic Dirichlet character of
	conductor dividing $8$. These twists give a lift
	$\bar\rho:G_{\Q,S}\to\mathrm{SL}_2(\F_5)$. Since its nonsolvable projective image $A_5$ precludes an invariant line
	over $\overline{\F}_5$, $\bar\rho$ is absolutely irreducible.
	
	\subsubsection{A quadratic extension of the sextic field}
	Fix a root $s$ of $h$ and let $U$ be its corresponding Sylow
	$5$-subgroup. Put $B=\Q(s)=L^{N(U)}$ and $F=L^U$, where $N(U)$
	is dihedral of order ten. We claim that
	\begin{equation}\label{wr:n:quadratic}
		F=B(\sqrt{qu}),\qquad u=-s^5-2s^4+9s^3+27s^2+16s-4.
	\end{equation}
	Substitution modulo $h$ shows that $u$ satisfies
	\[
	X^6-288X^5+20198X^4-14863X^3+2209X^2-102X+1=0.
	\]
	The constant term shows that $u$ is a unit. The polynomial is strictly
	positive on the nonpositive real axis, so every conjugate of $u$ is positive. Put $b=s^4+s^2+1$. Reduction
	modulo $h$ gives $u\equiv b^2\pmod4$. At each prime above $2$, the
	element $(b+\sqrt u)/2$ satisfies the integral polynomial
	$X^2-bX+(b^2-u)/4$ with unit derivative modulo $2$. Therefore
	$B(\sqrt u)/B$ is unramified there and also at the odd primes, since
	$u$ is a unit. Modulo $2$, the polynomial $h$ has the simple root $1$.
	At the corresponding degree-one prime above $2$, Hensel's lemma gives
	$s\equiv1\pmod8$ and hence $u\equiv5\pmod8$. In particular
	$B(\sqrt u)$ is a nontrivial totally real unramified quadratic
	extension of $B$.
	
	Consider the product of the quadratic characters of $F/B$ and
	$B(\sqrt q)/B$. For a prime $v\mid q$ of $B$, inertia in $L/\Q$
	has order two. If $e(v/q)=1$, the inertia group at a prime of $L$
	above $v$ lies in $N(U)$ and maps nontrivially into its quotient of
	order two. If $e(v/q)=2$, then $L/B$ is unramified at $v$.
	Thus $F/B$ ramifies exactly at the primes over $q$ with $e(v/q)=1$.
	These are precisely the primes over $q$ at which $B(\sqrt q)/B$
	ramifies, by the parity of $v(q)$. The two quadratic characters agree
	on tame inertia there. They are unramified at all other finite primes,
	since $q\equiv1\pmod4$, and trivial at the real primes. Their product
	is nontrivial, since $L$ has no quadratic subfield over $\Q$.
	
	There is at most one nontrivial totally real unramified quadratic
	extension of $B$. Two distinct ones would have compositum of degree
	$24$ over $\Q$ and root discriminant equal to that of $B$, at most
	$q^{1/3}<23.878$ by the discriminant of $h$. The unconditional lower
	bound for a totally real field of degree $24$ is $24.109$
	\cite[Table~2, row $n=24$]{OdlyzkoBounds}. The product character
	therefore cuts out $B(\sqrt u)$, proving \eqref{wr:n:quadratic}.
	
	\subsubsection{The principal ideal and the congruence modulo $25$}
	Write $[a_0,\ldots,a_5]=\sum_{i=0}^5a_i s^i$ and let $\sigma$ be
	the nonidentity element of $\Gal(F/B)$. Define
	\[
	\begin{aligned}
		t&=[-1614,4052,1023,-2378,-171,306],\\
		R&=[20,-108,-150,-34,16,5],\\
		J&=[122,-614,-242,243,41,-25],\\
		z&=[-2936,-2827,709,1005,-33,-90].
	\end{aligned}
	\]
	Reduction of polynomial products modulo $h$ gives
	\[
	RJ=1,\qquad (t^2-196R)h'(s)^2=q u z^2.
	\]
	By \eqref{wr:n:quadratic}, either root $\beta$ of $X^2-tX+49R$ thus
	generates $F/B$. It is integral and $\beta\sigma(\beta)=49R$.
	Consider the element
	\[
	w=\frac{\beta}{\sigma(\beta)}=\frac{J\beta^2}{49}.
	\]
	It is a unit at every finite prime away from $7$. Modulo $7$ we have
	\[
	h(Y)=(Y-1)(Y^5+Y^4+2Y^3+2Y^2+4Y+2).
	\]
	The second factor has no linear factor. An element in the sextic
	$A_5$-action with exactly one fixed letter has order five, so this
	factor is irreducible. At the degree-one prime of $B$ above $7$,
	$t$ is divisible by $7$. Both $\beta/7$ and $\sigma(\beta)/7$
	are integral there, since they satisfy $X^2-(t/7)X+R=0$, and their
	product is a unit. At the degree-five prime $t$ is a unit, as
	$5s^5+4s^4+2s^3+s^2+6s+3$, its reduction modulo $7$, is not a
	multiple of the quintic factor. The polynomial of $\beta$ has
	distinct roots $0,t$ in the residue field and splits locally.
	Since $\beta\sigma(\beta)=49R$, the valuations of $\beta$ at the
	two primes of $F$ above this degree-five prime are $2$ and $0$.
	Label them $P,\sigma P$ so that
	\begin{equation}\label{wr:n:principal}
		(w)=(P/\sigma P)^2.
	\end{equation}
	
	To determine $w$ at $5$, set
	\[
	e=[4,3,1,3,2,2]+[1,0,3,0,2,2]\beta.
	\]
	In the ring $(\Z/25\Z)[s,\beta]/(h(s),\beta^2-t\beta+49R)$,
	multiplication gives
	\[
	e^5=-1+[3,5,16,5,7,12]\beta
	=-1+(tJ/49)\beta=J\beta^2/49.
	\]
	It follows that
	\begin{equation}\label{wr:n:fifth-power}
		e^5\equiv w\pmod{25\OO_{F_v}}\qquad (v\mid5).
	\end{equation}
	The extension $F/\Q$ is unramified at $5$, so the $5$-adic logarithm
	gives $(1+5\OO_{F_v})^5=1+25\OO_{F_v}$. Consequently $w$ is a
	fifth power in each $F_v^\times$ for $v\mid5$.
	
	\subsubsection{Frobenius at $7$ and global reciprocity}
	Suppose that $T:G_{\Q,S}\to\GL_2(\Z/25\Z)$ lifts $\bar\rho$.
	Choose a basis in which $U$ is the projective image of the upper
	unipotent subgroup, and lift this basis modulo $25$. On $G_F$ the
	residual matrices have the form $\pm(I+aE_{12})$. Their scalar sign
	is a character. Twist $T|_{G_F}$ by that sign and call the resulting
	representation $T_F$. Both diagonal entries of $T_F$ reduce to one.
	Matrix multiplication now gives an additive character
	\[
	\mu:G_F\longrightarrow\F_5,\qquad
	\mu(g)=\frac{(T_F(g))_{21}}5\pmod5.
	\]
	It is unramified outside the primes over $5$ and $q$. At $q$ the
	decomposition group in $A_5$ centralizes inertia of order two and
	is therefore contained in its Klein four centralizer. Thus each
	residue degree $f$ over $q$ in $F$ is at most two, and
	$q^f\not\equiv1\pmod5$. Wild inertia is pro-$q$, and the tame
	Frobenius relation kills the inertia image of $\mu$. Hence $\mu$
	is unramified at every finite prime away from $5$.
	
	Choose an arithmetic Frobenius $g$ over the rational prime $7$ using
	a prime of $\overline{\Q}$ above $P$. Its projective residual image
	generates a Sylow subgroup $U'\ne U$: the residue degree of $P$ is
	five, so the decomposition group at the chosen prime of $L$ has
	trivial intersection with $U$. Choose $\epsilon\in\{\pm1\}$ so that
	$\epsilon\bar\rho(g)=I+N$ with $N^2=0$. We have $N_{21}\ne0$, since
	any nonzero upper triangular nilpotent is a multiple of $E_{12}$.
	Conjugating Lemma~\ref{wr:lem:unipotent-power} gives
	$(\epsilon T(g))^5=I+5N$, where $5N$ is independent of the chosen
	lift of $N$. Since $g^5$ gives Frobenius at $P$ and the sign
	normalization on $g^5$ is $\epsilon^5$, this yields
	$\mu(\operatorname{Frob}_P)=N_{21}$.
	An element of $N(U)$ inducing $\sigma$ inverts $U$. Its residual
	matrix is upper triangular with diagonal ratio $-1$. Conjugating
	$g^5$ by a lift of this element conjugates $N$ by the residual
	matrix, multiplying its lower left entry by $-1$. Consequently
	\[
	\mu(\operatorname{Frob}_{\sigma P})
	=-\mu(\operatorname{Frob}_P)\ne0.
	\]
	
	Apply global Artin reciprocity for $\mu$ to the principal id\`ele
	$w$. Its local contributions at $5$ vanish by
	\eqref{wr:n:fifth-power}, and the real primes contribute trivially
	to a character of order five. At the other finite primes $\mu$
	is unramified. Hence \eqref{wr:n:principal} gives
	\[
	0=2\bigl(\mu(\operatorname{Frob}_P)
	-\mu(\operatorname{Frob}_{\sigma P})\bigr)
	=4\mu(\operatorname{Frob}_P),
	\]
	a contradiction in $\F_5$. By Lemma~\ref{wr:lem:witt-descent},
	$\bar\rho\otimes_{\F_5}k'$ admits no $W_2(k')$-valued lift on $G_{\Q,S}$
	for any field extension $k'/\F_5$. This proves
	Theorem~\ref{thm:witt-coefficients}\textup{(1)}.
	
	\subsection{The function field example}\label{wr:c:section}
	
	\begin{proof}[Proof of Theorem~\ref{thm:witt-coefficients}\textup{(2)}]
		We start over $\F_{7^4}$, which contains a primitive $5$-th root $\zeta$.
		Let $X=\mathbb P^1\setminus\mu_5$, with base point $0$, and let $\Pi$
		be its geometric prime-to-$7$ fundamental group. There are inertia
		generators $a_0,\ldots,a_4$ with the single relation
		$a_0a_1a_2a_3a_4=1$, such that the rotation $s(y)=\zeta y$ satisfies
		$s_*(a_j)=a_{j+1}$, with indices modulo $5$.
		Indeed, the complex loops joined to $0$ by radial segments have these
		properties. Riemann existence and prime-to-$7$ specialization along
		the fixed section $0$ preserve their relation, inertia and rotation
		\cite[Expos\'e~XII, Corollaire~5.2, and Expos\'e~XIII, 2.10--2.12]{SGA1}.
		
		Put $G=\mathrm{SL}_2(\F_5)$ and
		\[
		N=E_{12},\qquad u=I+N,\qquad v=I+E_{21},\qquad A=vu^{-1}.
		\]
		Since
		$\prod_{j=0}^4u^jAu^{-j}=(Au)^5u^{-5}=I$, the prescription
		$\bar\rho_0(a_j)=u^jAu^{-j}$ defines $\bar\rho_0:\Pi\to G$ with
		$\bar\rho_0\circ s_*=\operatorname{Ad}(u)\circ\bar\rho_0$.
		
		Let $H$ be the inverse image of $G$ in $\GL_2(\Z/25\Z)$.
		Both groups have order prime to $7$. Since $\Pi$ is finitely
		generated, the sets of continuous homomorphisms from $\Pi$ to $G$
		and to $H$ are finite. After a finite extension of the constants
		to $\F_q$, arithmetic Frobenius $F$ fixes every homomorphism in
		these two sets under precomposition. Also $Fs_*=s_*F$, because
		$s$ is defined over $\F_q$ and fixes $0$.
		
		Choose $b$ with $b^{q-1}=\zeta$ and put $a=b^5\in\F_q$.
		The Frobenius orbit of $b$ is $\{b,b\zeta,\ldots,b\zeta^4\}$,
		so $x^5-a$ defines a prime $P$ of degree $5$.
		For $Y=\mathbb P^1_{\F_q}\setminus\{P\}$, the isomorphism
		$m_b:y\mapsto by$ identifies the maximal prime-to-$7$ quotient of
		$\pi_1(Y_{\overline{\F}_q})$ with $\Pi$.
		Since $m_b^{-1}m_{b^q}=s$, arithmetic Frobenius acts on this quotient by
		$\alpha=s_*F$, and $\alpha^5=F^5$.
		Since $\bar\rho_0F=\bar\rho_0$, we have $\bar\rho_0\alpha=\operatorname{Ad}(u)\bar\rho_0$.
		The section $0$ identifies the corresponding arithmetic quotient
		with $\Pi\rtimes\widehat{\Z}$. The continuous map
		$(\gamma,z)\mapsto \bar\rho_0(\gamma)u^{z\bmod5}$ on
		$\Pi\rtimes\widehat{\Z}$ therefore defines
		$\bar\rho:\pi_1(Y)=G_{\F_q(x),\{P\}}\to G$.
		Its image contains $u,A$, and $v=Au$. The fixed lines of $u$ and $v$
		are distinct, so it is absolutely irreducible.
		
		Suppose $\bar\rho$ has a lift over $\Z/25\Z$, with Frobenius matrix
		$T$. Its geometric restriction factors through $f:\Pi\to H$.
		Our choice of $F$ gives $fF=f$, so
		$f\alpha^5=fF^5=f$. Consequently $T^5$ centralizes $f(\Pi)$.
		But Lemma~\ref{wr:lem:unipotent-power} gives $T^5=I+5N$,
		which does not commute with $f(a_0)$, since
		$[N,A]_{11}=1$ modulo $5$.
		Thus $\bar\rho$ has no lift over $\Z/25\Z$. Lemma~\ref{wr:lem:witt-descent}
		then excludes a $W_2(k')$-valued lift of $\bar\rho\otimes_{\F_5}k'$ on
		$G_{\F_q(x),\{P\}}$ for every field extension $k'/\F_5$.
	\end{proof}

	\section{Representations with \texorpdfstring{$p$}{p}-solvable images and the choice of ramification set}
	\label{sec:solvable-and-ramification}
	
	\subsection{Representations with \texorpdfstring{$p$}{p}-solvable image}
	\begin{proof}[Proof of Proposition~\ref{prop:p-solvable}]
		By \cite[Theorem~1.7]{ff:Bockle}, we may assume that $\operatorname{char}K\ne p$. By Lemma~\ref{ff:scalar-extension}, we may assume that $\bar{\rho}$ is absolutely irreducible. Since the image of $\bar{\rho}$ is $p$-solvable, our claim follows from the Fong--Swan theorem \cite[Section~16.3, Theorem~38]{Serre}.
	\end{proof}
	
	\subsection{Restrictions on the set of allowed primes}
	
	\begin{proof}[Proof of Theorem~\ref{thm:ramification-set}]
		\textup{(1)} Let $L$ be the splitting field over $\Q$ of $x^5+3x^3+6x^2+2x+1$,
		and put $M=KL$. Kim and Miller show that $M/K$ is an $A_5$-extension
		unramified at every finite prime and that $M$ is totally imaginary
		with class number one \cite[Section~1, Theorem~1.1]{KimMiller}.
		Use the quotient $G_{K,S_\infty}\twoheadrightarrow\Gal(M/K)$ and the
		natural representation of $A_5\simeq\mathrm{SL}_2(\F_4)$ to define
		$\bar\rho$. Note that the representation $\bar{\rho}$ is absolutely irreducible.
		
		Suppose that $\rho$ were a characteristic zero lift of $\bar{
			\rho}$ on $G_{K,S_\infty}$. We view $\rho$ as a representation of $G_{K}$ via the natural surjection $G_{K}\to G_{K,S_{\infty}}$. Since $\bar\rho|_{G_M}$ is trivial, $\rho(G_M)$ lies in the pro-$2$ kernel of reduction. Any nontrivial pro-$2$ image has a continuous
		quotient of order two. This would give a quadratic extension of $M$
		unramified at every finite prime, which is impossible by class field
		theory since $M$ is totally imaginary with class number one.
		Hence $\rho$ factors through $A_5$ and its determinant is trivial
		because $A_5$ is perfect. In characteristic zero, a matrix in
		$\mathrm{SL}_2$ whose square is the identity is $I$ or $-I$.
		Both reduce to $I$ in characteristic $2$, whereas every involution
		of $A_5$ acts nontrivially in the natural residual representation. This is a contradiction. We are done.
		
		\smallskip
		\noindent\textup{(2)} For each prime $p$, there is a smooth projective geometrically connected curve $X$ over $\F_p$ for which
		$\pi_1(X)$ admits, for every $r\geq4$, an absolutely irreducible
		representation $\bar\rho_r$ with image isomorphic to
		$\mathrm{SL}_2(\F_{p^r})$ \cite[Theorem~1.7]{LX26}.
		For all sufficiently large $r$, this representation has no
		characteristic zero lift by \cite[Corollary~1.10]{LX26}. Thus, we can
		take $K=\F_p(X)$. This completes our proof.
	\end{proof}

	\begingroup
	\renewcommand{\addcontentsline}[3]{}
	\section*{AI use statement}
	The ideas in this manuscript are the author's own. The author used a large language model (LLM) to help identify candidate examples for
	Theorems~\ref{thm:fixed-support} and~\ref{thm:witt-coefficients}. The author also used LLM to check the mathematical proofs.
	\par\endgroup

\end{document}